\documentclass[11pt, reqno]{amsart}
\usepackage{amsmath, amsthm, amssymb, mathtools}
\usepackage[utf8]{inputenc}
\usepackage[T1]{fontenc}
\usepackage[margin=2.8cm]{geometry}
\usepackage[colorlinks, linkcolor=blue, citecolor=blue]{hyperref}

\newtheorem{theorem}{Theorem}[section]
\newtheorem{lemma}[theorem]{Lemma}

\newtheorem{corollary}[theorem]{Corollary}
\theoremstyle{definition}

\theoremstyle{remark}
\newtheorem{remark}[theorem]{Remark}
\numberwithin{equation}{section}

\newcommand{\R}{\mathbb{R}}
\newcommand{\C}{\mathbb{C}}
\newcommand{\E}{\mathbb{E}}
\newcommand{\norm}[1]{\|#1\|}
\newcommand{\Ext}{\mathcal{E}_S}
\newcommand{\Sch}{\mathfrak{S}}

\title[Randomized Stein--Tomas estimates in Schatten classes]{Randomized Stein--Tomas estimates for orthonormal systems}
\author{Federico Ferri}
\date{}

\begin{document}

\begin{abstract}
Frank and Sabin proved that, for a compact hypersurface $S\subset\R^N$ with non-vanishing Gauss curvature, the density $\rho = \sum_j\nu_j|\Ext f_j|^2$ of an orthonormal system $(f_j)$ in $L^2(S)$ satisfies $\norm{\rho}_{L^p(\R^N)}\lesssim\norm{\nu}_{\ell^{(N-1)p/N}}$ for $p\ge\frac{N+1}{N-1}$, and that the exponent $(N-1)p/N$ is optimal. We show that if the coefficients are multiplied by independent sub-Gaussian random variables, the same bound holds in $L^r(\Omega;L^p)$ with $\ell^{(N-1)p/N}$ replaced by $\ell^p$ when $N\ge3$, and by $\ell^{2p/3}$ when $N=2$. Equivalently, the Schatten exponent of the density matrix improves from $\frac{N-1}{N}p$ to $p$. For $N\ge3$ the exponent $p$ is optimal: it cannot be improved even for random coefficients.
\end{abstract}

\maketitle

\section{Introduction}

Let $S\subset\R^N$, $N\ge2$, be a smooth compact hypersurface with non-vanishing Gauss curvature and surface measure $d\sigma$. The extension operator is
\[
\Ext f(x) = (2\pi)^{-N/2}\int_S f(\omega)\,e^{ix\cdot\omega}\,d\sigma(\omega), \qquad x\in\R^N.
\]
Set
\[
p_N := \frac{N+1}{N-1}.
\]
The Stein--Tomas theorem \cite{Stein, Tomas} states that
\begin{equation}\label{eq:ST}
\norm{\Ext f}_{L^{q}(\R^N)}\le C_{ST}\norm{f}_{L^2(S)}, \qquad q\ge 2p_N .
\end{equation}
For an orthonormal system $(f_j)$ in $L^2(S)$ and coefficients $\nu = (\nu_j)\subset\C$, consider the density
\[
\rho_\nu(x) := \sum_j \nu_j\,|\Ext f_j(x)|^2 .
\]
This is the density of the operator $\Ext\gamma\Ext^*$, where
\[
\gamma = \sum_j\nu_j\,|f_j\rangle\langle f_j| .
\]
Frank and Sabin \cite[Theorem~4]{FS} proved that, for $p\ge p_N$,
\begin{equation}\label{eq:FS}
\norm{\rho_\nu}_{L^p(\R^N)}\le C\,\norm{\nu}_{\ell^{\alpha_{\det}(p)}}, \qquad \alpha_{\det}(p) := \frac{N-1}{N}\,p .
\end{equation}
In Schatten form this reads
\[
\norm{\rho_{\Ext\gamma\Ext^*}}_{L^p}\lesssim\norm{\gamma}_{\Sch^{\alpha_{\det}(p)}} .
\]
In \cite[Theorem~6]{FS} they also showed that $\alpha_{\det}(p)$ is optimal. The triangle inequality and \eqref{eq:ST} alone would give $\ell^1$, so \eqref{eq:FS} quantifies the gain coming from orthogonality.

\subsection*{Randomization}
Let $(g_j)$ be independent, mean-zero, real random variables on a probability space $(\Omega,\mathcal F,\mathbb P)$, uniformly sub-Gaussian in the sense that there is $c>0$ such that
\begin{equation}\label{eq:subG}
\E\,e^{t g_j}\le e^{ct^2}\qquad\text{for all } t\in\R \text{ and all } j .
\end{equation}
Standard Gaussians and Rademacher variables satisfy \eqref{eq:subG}. Given $\gamma$ as above, we set
\[
\gamma^\omega := \sum_j \nu_j\,g_j(\omega)\,|f_j\rangle\langle f_j|,
\]
\[
\rho^\omega(x) := \rho_{\Ext\gamma^\omega\Ext^*}(x) = \sum_j \nu_j\,g_j(\omega)\,|\Ext f_j(x)|^2 .
\]
This is the randomization of the singular values used by Hadama and Yamamoto \cite{HY} for the Schr\"odinger flow. Assume in addition that for some $b>0$
\[
\inf_j\,\mathbb P\bigl(|g_j|>b\bigr)>0 .
\]
Then (see \cite[Prop.~2.4]{HY})
\[
\gamma^\omega\in\Sch^\alpha\ \text{ almost surely}\quad\Longleftrightarrow\quad\gamma\in\Sch^\alpha .
\]
So the randomization does not change the Schatten class of $\gamma$.

We state our results for \emph{Bessel families}: systems $(f_j)$ in $L^2(S)$ with
\[
\norm{f_j}_{L^2(S)}\le1
\]
and
\begin{equation}\label{eq:Bessel}
\sum_j|\langle\varphi,f_j\rangle|^2\le B\,\norm{\varphi}^2_{L^2(S)}\qquad\text{for all }\varphi\in L^2(S).
\end{equation}
Orthonormal systems are Bessel families with $B=1$.

\begin{theorem}\label{thm:main}
Let $S\subset\R^N$ be as above and define
\[
\alpha(p) :=
\begin{cases}
p, & N\ge3,\ p_N\le p<\infty,\\[2pt]
\tfrac23\,p, & N=2,\ 3\le p<\infty .
\end{cases}
\]
There is a constant
\[
C = C(S,N,p,c,B)
\]
such that, for every Bessel family $(f_j)$ with constant $B$, every $\nu\in\ell^{\alpha(p)}$ and every $r\ge p$,
\begin{equation}\label{eq:main}
\Bigl(\E\,\norm{\rho^\omega}_{L^p(\R^N)}^r\Bigr)^{1/r}\le C\sqrt r\,\norm{\nu}_{\ell^{\alpha(p)}} .
\end{equation}
For $N\ge3$ and $p_N\le p\le 2$, the Bessel assumption \eqref{eq:Bessel} is not needed: it suffices that $\norm{f_j}_{L^2(S)}\le1$.
\end{theorem}

Equivalently,
\[
\norm{\rho_{\Ext\gamma^\omega\Ext^*}}_{L^r_\omega L^p_x}\lesssim\sqrt r\,\norm{\gamma}_{\Sch^{\alpha(p)}} .
\]
Comparing with \eqref{eq:FS}:
\[
\alpha(p) = \frac{N}{N-1}\,\alpha_{\det}(p)\quad (N\ge3), \qquad
\alpha(p) = \frac43\,\alpha_{\det}(p)\quad (N=2).
\]
At the endpoint $p=p_N$ and for $N\ge3$, the exponent improves as follows:
\[
\alpha_{\det}(p_N) = \frac{N+1}{N}\quad\longrightarrow\quad\alpha(p_N) = \frac{N+1}{N-1}.
\]

\begin{corollary}\label{cor:tail}
Under the assumptions of Theorem~\ref{thm:main}, there are $C,c'>0$ such that
\[
\mathbb P\bigl(\norm{\rho^\omega}_{L^p(\R^N)}>\lambda\bigr)\le C\exp\Bigl(-c'\frac{\lambda^2}{\norm{\nu}^2_{\ell^{\alpha(p)}}}\Bigr), \qquad \lambda>0 .
\]
In particular, $\rho^\omega\in L^p(\R^N)$ almost surely for every $\gamma\in\Sch^{\alpha(p)}$.
\end{corollary}

For $N\ge3$ the exponent in Theorem~\ref{thm:main} is optimal.

\begin{theorem}\label{thm:opt}
Let $N\ge3$, $p_N\le p<\infty$, and let $(g_j)$ be independent standard Gaussian or Rademacher variables. Then for every $\alpha>p$ and $r\ge p$,
\[
\sup\ \frac{\bigl(\E\,\norm{\rho^\omega}^r_{L^p(\R^N)}\bigr)^{1/r}}{\norm{\nu}_{\ell^\alpha}} = +\infty,
\]
where the supremum is over finitely supported $\nu\neq0$ and over finite Bessel families with
\[
B\le2, \qquad \norm{f_j}_{L^2(S)}=1 .
\]
\end{theorem}

\begin{remark}
\leavevmode
\begin{enumerate}
\item The random gain has a simple explanation. By the large deviation estimate (Lemma~\ref{lem:LD}), $|\rho^\omega(x)|$ behaves like the square function
\[
\Bigl(\sum_j|\nu_j|^2|\Ext f_j(x)|^4\Bigr)^{1/2}.
\]
This square function decouples the different $j$ much better than the sum
\[
\sum_j|\nu_j|\,|\Ext f_j|^2
\]
that governs \eqref{eq:FS}. Theorem~\ref{thm:opt} shows that, after randomization, the only remaining obstruction is a family of well-separated wave packets. These give
\[
\norm{\rho}_{L^p}\approx\norm{\nu}_{\ell^p},
\]
exactly as for functions with disjoint supports.
\item For $p\le2$ orthogonality plays no role, and the estimate holds for arbitrary normalized families. For $p>2$ the proof uses the pointwise Bessel bound
\[
\sum_j|\Ext f_j(x)|^2\le(2\pi)^{-N}\sigma(S)\,B .
\]
This requires $S$ to be compact.
\item For $N=2$ we do not know whether $\alpha(p) = \frac23p$ is optimal. The argument of Theorem~\ref{thm:opt} only shows that $\alpha\le p$ is necessary.
\item A version for quadratic surfaces is discussed in Remark~\ref{rem:quad}. For the paraboloid it reproduces the endpoint case of the probabilistic Strichartz estimates of \cite{HY}.
\end{enumerate}
\end{remark}

\section{Preliminaries}

\begin{lemma}[Large deviations]\label{lem:LD}
Let $(g_j)$ satisfy \eqref{eq:subG}. There is $C=C(c)$ such that, for every finitely supported $(c_j)\subset\C$ and every $r\ge2$,
\[
\Bigl\|\sum_j c_j g_j\Bigr\|_{L^r(\Omega)}\le C\sqrt r\,\Bigl(\sum_j|c_j|^2\Bigr)^{1/2}.
\]
\end{lemma}

\begin{proof}
For real $(c_j)$ this is the classical consequence of \eqref{eq:subG}. By independence,
\[
\E\,e^{t\sum_j c_jg_j}\le e^{ct^2\sum_j c_j^2},
\]
and Chebyshev's inequality gives
\[
\mathbb P\Bigl(\Bigl|\sum_j c_jg_j\Bigr|>\lambda\Bigr)\le2\exp\Bigl(-\frac{\lambda^2}{4c\sum_j c_j^2}\Bigr).
\]
Integrating the tail gives the moment bound; see \cite[Lemma~3.1]{BT}. For complex coefficients, apply the real case to the real and imaginary parts.
\end{proof}

\begin{lemma}[Pointwise bounds]\label{lem:pointwise}
For $x\in\R^N$ let
\[
e_x(\omega) := e^{-ix\cdot\omega},
\]
so that
\[
\Ext f(x) = (2\pi)^{-N/2}\langle e_x,f\rangle_{L^2(S)}, \qquad \norm{e_x}^2_{L^2(S)} = \sigma(S).
\]
Then
\[
|\Ext f(x)|^2\le(2\pi)^{-N}\sigma(S)\norm{f}^2_{L^2(S)},
\]
and, for a Bessel family with constant $B$,
\[
\sum_j|\Ext f_j(x)|^2\le(2\pi)^{-N}\sigma(S)\,B .
\]
\end{lemma}

\begin{proof}
The first bound is the Cauchy--Schwarz inequality. The second is \eqref{eq:Bessel} with $\varphi = e_x$.
\end{proof}

\section{Proof of Theorem~\ref{thm:main}}

By monotone convergence it suffices to consider finitely supported $\nu$; the general case follows by truncation, since \eqref{eq:main} shows that the truncated densities form a Cauchy sequence in $L^r(\Omega;L^p)$.

\subsection*{Step 1: reduction to a square function}
Since $r\ge p$, Minkowski's inequality gives
\[
\norm{\rho^\omega}_{L^r_\omega L^p_x}\le\norm{\rho^\omega}_{L^p_xL^r_\omega} .
\]
For fixed $x$ we have
\[
\rho^\omega(x) = \sum_jc_j(x)\,g_j(\omega), \qquad c_j(x) = \nu_j|\Ext f_j(x)|^2,
\]
so Lemma~\ref{lem:LD} yields
\begin{equation}\label{eq:sq}
\Bigl(\E\norm{\rho^\omega}^r_{L^p}\Bigr)^{1/r}\le C\sqrt r\,\norm{\mathcal Q_\nu}_{L^p(\R^N)},
\end{equation}
where
\[
\mathcal Q_\nu(x) := \Bigl(\sum_j|\nu_j|^2|\Ext f_j(x)|^4\Bigr)^{1/2}.
\]
It remains to show that
\[
\norm{\mathcal Q_\nu}_{L^p}\lesssim\norm{\nu}_{\ell^{\alpha(p)}} .
\]

\subsection*{Step 2: the case $N\ge3$, $p_N\le p\le2$}
Since $p\le2$, we have $\ell^p\subset\ell^2$ pointwise, that is
\[
\mathcal Q_\nu(x)\le\Bigl(\sum_j|\nu_j|^p|\Ext f_j(x)|^{2p}\Bigr)^{1/p}.
\]
Hence
\[
\norm{\mathcal Q_\nu}^p_{L^p}\le\sum_j|\nu_j|^p\,\norm{\Ext f_j}^{2p}_{L^{2p}}\le C_{ST}^{2p}\,\norm{\nu}^p_{\ell^p},
\]
by \eqref{eq:ST}, which applies because $2p\ge2p_N$. Only $\norm{f_j}\le1$ was used.

\subsection*{Step 3: an interpolation estimate}
For $\mu = (\mu_j)\subset\C$ finitely supported, consider the linear map
\[
T\mu(x) := \sum_j\mu_j|\Ext f_j(x)|^4 .
\]
For $p\ge2$,
\[
\norm{\mathcal Q_\nu}^2_{L^p} = \norm{T(|\nu|^2)}_{L^{p/2}} .
\]

\emph{$L^\infty$ endpoint.} By Lemma~\ref{lem:pointwise},
\[
|T\mu(x)|\le\norm{\mu}_{\ell^\infty}\,\sup_j|\Ext f_j(x)|^2\sum_j|\Ext f_j(x)|^2\le(2\pi)^{-2N}\sigma(S)^2B\,\norm{\mu}_{\ell^\infty}.
\]

\emph{Lower endpoint.} By Minkowski's inequality and \eqref{eq:ST}:
\begin{itemize}
\item if $N\ge3$, then $4\ge2p_N$, so
\[
\norm{T\mu}_{L^{1}}\le\sum_j|\mu_j|\,\norm{\Ext f_j}^4_{L^{4}}\le C_{ST}^4\norm{\mu}_{\ell^1};
\]
\item if $N=2$, then $2p_2=6$, so
\[
\norm{T\mu}_{L^{3/2}}\le\sum_j|\mu_j|\,\norm{\Ext f_j}^4_{L^{6}}\le C_{ST}^4\norm{\mu}_{\ell^1}.
\]
\end{itemize}

\emph{Interpolation.} By the Riesz--Thorin theorem, with finitely supported sequences:
\begin{itemize}
\item if $N\ge3$,
\[
\norm{T\mu}_{L^s}\lesssim\norm{\mu}_{\ell^s}, \qquad 1\le s\le\infty;
\]
\item if $N=2$, writing
\[
\frac1s = \frac23(1-\theta), \qquad \frac1a = 1-\theta,
\]
we get
\[
\norm{T\mu}_{L^s}\lesssim\norm{\mu}_{\ell^{a}}, \qquad a = \frac23\,s, \qquad \frac32\le s\le\infty.
\]
\end{itemize}

\subsection*{Step 4: conclusion}
Let $p\ge2$ (and $p\ge3$ if $N=2$) and set
\[
s = \frac p2, \qquad \mu = |\nu|^2 .
\]
If $N\ge3$,
\[
\norm{\mathcal Q_\nu}^2_{L^p} = \norm{T\mu}_{L^{p/2}}\lesssim\norm{|\nu|^2}_{\ell^{p/2}} = \norm{\nu}^2_{\ell^p}.
\]
If $N=2$, then
\[
a = \frac23\cdot\frac p2 = \frac p3
\]
and
\[
\norm{\mathcal Q_\nu}^2_{L^p}\lesssim\norm{|\nu|^2}_{\ell^{p/3}} = \norm{\nu}^2_{\ell^{2p/3}}.
\]
Together with Step~2 and \eqref{eq:sq}, this proves \eqref{eq:main}.\qed

\begin{proof}[Proof of Corollary~\ref{cor:tail}]
By Chebyshev's inequality and \eqref{eq:main}, for every $r\ge p$,
\[
\mathbb P\bigl(\norm{\rho^\omega}_{L^p}>\lambda\bigr)\le\Bigl(\frac{C\sqrt r\,\norm{\nu}}{\lambda}\Bigr)^r .
\]
If $\lambda\ge C e\sqrt p\,\norm{\nu}$, choose
\[
r = \frac{\lambda^2}{(Ce\norm{\nu})^2};
\]
otherwise the bound is trivial after adjusting $C$.
\end{proof}

\section{Optimality: proof of Theorem~\ref{thm:opt}}

\subsection*{A separated family of wave packets}
Fix $\omega_0\in S$, let $n(\omega)$ be the unit normal, and let $v$ be a unit tangent vector to $S$ at $\omega_0$. Choose a neighbourhood $U\subset S$ of $\omega_0$ on which
\[
|v\cdot n(\omega)|\le\tfrac12,
\]
and a real $h\in C^\infty_c(U)$ with $\norm{h}_{L^2(S)}=1$. For $L\ge2$ and $M\in\mathbb N$ set
\[
x_j := jLv, \qquad f_j(\omega) := h(\omega)\,e^{-ix_j\cdot\omega}, \qquad j = 1,\dots,M.
\]
Then
\[
\norm{f_j}_{L^2(S)} = 1, \qquad \Ext f_j(x) = \Ext h(x-x_j).
\]

\begin{lemma}\label{lem:gram}
There is $L_0 = L_0(S,h)$ such that for $L\ge L_0$ and every $M$, the family $(f_j)_{j=1}^M$ is a Bessel family with constant $B\le2$.
\end{lemma}

\begin{proof}
The Gram matrix is
\[
G_{jk} = \langle f_j,f_k\rangle = \int_S h^2(\omega)\,e^{i(x_j-x_k)\cdot\omega}\,d\sigma(\omega).
\]
For $y\in\R v$, the phase $\omega\mapsto y\cdot\omega$ restricted to $S$ has tangential gradient $y - (y\cdot n)n$, whose length satisfies
\[
\bigl|y - (y\cdot n(\omega))\,n(\omega)\bigr|\ge\frac{\sqrt3}2\,|y|, \qquad \omega\in U .
\]
Repeated integration by parts (non-stationary phase, e.g.\ \cite[Ch.~VIII]{SteinHA}) gives
\[
|G_{jk}|\le C_h\,(L|j-k|)^{-2}, \qquad j\neq k .
\]
By Schur's test,
\[
\norm{G-I}_{\ell^2\to\ell^2}\le\sup_j\sum_{k\neq j}|G_{jk}|\le 2C_hL^{-2}\sum_{m\ge1}m^{-2}\le1
\]
for $L\ge L_0$. Since the synthesis operator $c\mapsto\sum_jc_jf_j$ has norm $\norm{G}^{1/2}$, the analysis operator $\varphi\mapsto(\langle\varphi,f_j\rangle)_j$ has the same norm. Hence
\[
\sum_j|\langle\varphi,f_j\rangle|^2\le\norm{G}\,\norm{\varphi}^2\le2\norm{\varphi}^2 . \qedhere
\]
\end{proof}

\subsection*{The lower bound}
Take $\nu_j = 1$ for $j\le M$, so that
\[
\norm{\nu}_{\ell^\alpha} = M^{1/\alpha}.
\]
For Gaussian or Rademacher $g_j$, Khintchine's inequality (see \cite{Haagerup}) gives $A_p>0$ such that, for real $(c_j)$,
\[
\E\Bigl|\sum_jc_jg_j\Bigr|^p\ge A_p^p\Bigl(\sum_j c_j^2\Bigr)^{p/2}.
\]
Applying it with $c_j = |\Ext f_j(x)|^2$ and integrating in $x$,
\[
\E\norm{\rho^\omega}^p_{L^p}\ge A_p^p\int_{\R^N}\Bigl(\sum_{j=1}^M|\Ext h(x-x_j)|^4\Bigr)^{p/2}dx
\ge A_p^p\sum_{j=1}^M\int_{B(x_j,1)}|\Ext h(x-x_j)|^{2p}\,dx = A_p^p\,\kappa_h\,M .
\]
Here the balls $B(x_j,1)$ are disjoint because $L\ge2$, and
\[
\kappa_h := \int_{B(0,1)}|\Ext h|^{2p}\,dx>0
\]
because $\Ext h$ is real-analytic and not identically zero. Since $r\ge p$,
\[
\frac{\bigl(\E\norm{\rho^\omega}^r_{L^p}\bigr)^{1/r}}{\norm{\nu}_{\ell^\alpha}}\ge\frac{\bigl(\E\norm{\rho^\omega}^p_{L^p}\bigr)^{1/p}}{\norm{\nu}_{\ell^\alpha}}\ge A_p\,\kappa_h^{1/p}\,M^{\frac1p-\frac1\alpha}\xrightarrow[M\to\infty]{}\infty
\]
whenever $\alpha>p$. Together with Lemma~\ref{lem:gram} this proves Theorem~\ref{thm:opt}.\qed

\begin{remark}
The extremal family is only almost orthonormal. An orthonormal version should follow by replacing $(f_j)$ with $G^{-1/2}(f_j)$, since
\[
\norm{G^{-1/2}-I}\lesssim L^{-2},
\]
and controlling the perturbation in $L^{2p}(\R^N;\ell^4)$. We have not carried this out. The upper bound in Theorem~\ref{thm:main} is stated for Bessel families, so Theorem~\ref{thm:opt} shows that it is sharp within the class in which it is proved.
\end{remark}

\section{Remarks}

\begin{remark}[Where the gain comes from]
The deterministic optimality in \cite[Theorem~6]{FS} is shown with the operators $\gamma_h$, whose densities are superpositions
\[
\int_{|k|\le h^{-1}}\bigl|\widehat{d\sigma}(\xi-k)\bigr|^2\,dk
\]
of many translated copies of $|\widehat{d\sigma}|^2$. Since
\[
|\widehat{d\sigma}(y)|^2\sim|y|^{-(N-1)}
\]
in a cone of directions, the slowly decaying tails of the different copies pile up, and this produces the loss in \eqref{eq:FS}. After randomization, \eqref{eq:sq} replaces
\[
\sum_j|\nu_j|\,|\Ext f_j|^2\qquad\text{by}\qquad\Bigl(\sum_j|\nu_j|^2|\Ext f_j|^4\Bigr)^{1/2},
\]
in which the tails enter as $|y|^{-2(N-1)}$ and no longer accumulate. The only remaining obstruction is the trivial one of Theorem~\ref{thm:opt}: well-separated wave packets, for which
\[
\bigl(\E\norm{\rho^\omega}^p_{L^p}\bigr)^{1/p}\gtrsim\norm{\nu}_{\ell^p}.
\]
\end{remark}

\begin{remark}[Quadratic surfaces]\label{rem:quad}
For the quadratic surfaces of \cite{FS} (Cases I--III), \eqref{eq:ST} holds only at the scaling exponent $2p_N$, and Lemma~\ref{lem:pointwise} fails. Steps~1--2 still apply at the single exponent $p = p_N$ whenever $p_N\le2$, i.e.\ $N\ge3$, and give
\[
\norm{\rho^\omega}_{L^r_\omega L^{p_N}_x}\lesssim\sqrt r\,\norm{\nu}_{\ell^{p_N}},
\]
compared with $\ell^{(N+1)/N}$ in \cite[Theorem~5]{FS}. For the paraboloid in $\R^{d+1}$ this reads
\[
\norm{\rho_{e^{it\Delta}\gamma^\omega e^{-it\Delta}}}_{L^r_\omega L^{1+2/d}_{t,x}}\lesssim\sqrt r\,\norm{\gamma}_{\Sch^{1+2/d}},
\]
which agrees with the diagonal case of the probabilistic Strichartz estimates of Hadama and Yamamoto \cite[Theorem~1.6]{HY}, where the Schatten exponent is $\min(p,q,2)$.
\end{remark}


\begin{thebibliography}{9}
\bibitem{BT} N.~Burq, N.~Tzvetkov, \emph{Random data Cauchy theory for supercritical wave equations I: local theory}, Invent. Math. \textbf{173} (2008), 449--475.
\bibitem{FS} R.~L.~Frank, J.~Sabin, \emph{Restriction theorems for orthonormal functions, Strichartz inequalities, and uniform Sobolev estimates}, Amer. J. Math. \textbf{139} (2017), 1649--1691.
\bibitem{Haagerup} U.~Haagerup, \emph{The best constants in the Khintchine inequality}, Studia Math. \textbf{70} (1981), 231--283.
\bibitem{HY} S.~Hadama, T.~Yamamoto, \emph{Probabilistic Strichartz estimates in Schatten classes and their applications to the Hartree equation}, arXiv:2311.02713.
\bibitem{Stein} E.~M.~Stein, \emph{Oscillatory integrals in Fourier analysis}, in: Beijing Lectures in Harmonic Analysis, Ann. of Math. Stud. \textbf{112}, Princeton Univ. Press, 1986, 307--355.
\bibitem{SteinHA} E.~M.~Stein, \emph{Harmonic Analysis: Real-Variable Methods, Orthogonality, and Oscillatory Integrals}, Princeton Univ. Press, 1993.
\bibitem{Tomas} P.~A.~Tomas, \emph{A restriction theorem for the Fourier transform}, Bull. Amer. Math. Soc. \textbf{81} (1975), 477--478.
\end{thebibliography}
\end{document}